\documentclass[11pt]{amsart}
\usepackage[a4paper, total={6in, 8in}]{geometry}
\usepackage{enumerate}
\usepackage{amsmath}
\usepackage{amssymb,latexsym}
\usepackage{amsthm}
\usepackage[hidelinks]{hyperref}
\usepackage{cleveref}
\usepackage{color}

\DeclareMathOperator{\C}{\mathcal{C}}
\DeclareMathOperator{\Aut}{Aut}
\DeclareMathOperator{\End}{End}

\newtheorem{theorem}{Theorem}[section]
\newtheorem{problem}[theorem]{Problem}
\newtheorem{lemma}[theorem]{Lemma}
\newtheorem{corollary}[theorem]{Corollary}
\newtheorem{definition}[theorem]{Definition}
\newtheorem{proposition}[theorem]{Proposition}

\newtheorem{remark}[theorem]{Remark}
\newtheorem*{kantorconjecture}{Kantor's conjecture}
\newcommand{\cT}{{\mathcal T}}
\newcommand{\cTt}{\cT^{\triangle}}
\newcommand{\cX}{{\mathcal X}}
\newcommand{\F}{{\mathbb F}}
\newcommand{\SSS}{{\mathbb S}}
\newcommand{\NN}{{\mathbb N}}
\newcommand{\Tr}{\mathrm{Tr}}
\newcommand{\GL}{\hbox{{\rm GL}}}
\newcommand{\K}{{\mathbb K}}
\newcommand{\LL}{{\mathbb L}}

\newcommand{\N}{\mathrm{N}}
\newcommand{\lid}{\mathcal{I}_{\ell}}
\newcommand{\rid}{\mathcal{I}_{r}}
\newcommand{\cen}{\mathrm{C}}
\newcommand{\E}{\mathbb{E}}
\newcommand{\id}{\mathrm{id}}
\newcommand{\ft}{\mathfrak{t}}
\newcommand{\trp}{\top}

\title[Superpolynomially many nonisotopic semifields of odd characteristic]{Superpolynomially many nonisotopic semifields of odd characteristic}

\author[L. Kölsch]{Lukas Kölsch}
\address{Lukas Kölsch,  \textnormal{Department of Mathematics and Statistics, University of South Florida,  140 7th Ave. South, St. Petersburg, FL 33701, USA \\}}
\email{lukas.koelsch.math@gmail.com}

\author[P. Santonastaso]{Paolo Santonastaso}
\address{Paolo Santonastaso, \textnormal{Department of Mathematics and Applications ``R. Caccioppoli'', University of Naples Federico II, Via Cintia, Monte Sant'Angelo, 80126 Naples, Italy \\}}
\email{paolo.santonastaso@unina.it}

\author[Y. Zhou]{Yue Zhou}
\address{Yue Zhou, \textnormal{College of Science, National University of Defense Technology, 410073 Changsha,
		China}}
\email{yue.zhou.ovgu@outlook.de}
\date{}

\begin{document}
	
	\begin{abstract}
		For a prime power $N$, let $s(N)$ be the number of isotopy classes
		of finite semifields of order $N$ or, equivalently, the number of
		isomorphism classes of semifield planes of order $N$.
		Kantor conjectured that $s(N)$ is not bounded above by any polynomial
		in $N$. For even $N$ this follows from a construction of Kantor and
		Williams [W.~M. Kantor and M.~E. Williams,
		\emph{Symplectic semifield planes and $\mathbb{Z}_4$-linear codes},
		Trans.\ Amer.\ Math.\ Soc.\ \textbf{356} (2004), 895--938]. We prove the conjecture in every odd characteristic.
		For every odd prime power $q$ and every integer $r\geq5$, we show
		that $s(N)>N^{r-4}$ for $N=q^{2^{r+1}}$. Using a tower of quadratic extensions, we construct $N^r$ distinct
		spread sets associated with semifields of order $N$ that are
		two-dimensional over their right nucleus. We show that fewer than
		$N^4$ of these spread sets belong to any given isotopy class. 
	\end{abstract}
	
	\maketitle
	\medskip
	
	
	\section{Introduction}

	A finite \emph{semifield} is a finite division algebra in which
	multiplication need not be associative. More explicitly, it is a
	finite set $\SSS$ of at least two elements with two operations $+$
	and $\star$ such that $(\SSS,+)$ is an abelian group, both
	distributive laws hold, and $a\star b=0$ implies $a=0$ or $b=0$.
	We also require a two-sided multiplicative identity. Dropping this
	last requirement gives a \emph{presemifield}. The order of a semifield is a prime power. By Wedderburn's
	theorem, the associative semifields are
	precisely the finite fields. Dickson published the first examples of
	nonassociative semifields in
	1906; see \cite{dickson1906linear,dickson1906commutative}.

	Every semifield coordinatizes a projective plane. The planes obtained
	in this way, called \emph{semifield planes}, are precisely the
	translation planes whose duals are also translation planes. A semifield
	plane is Desarguesian if and only if the coordinatizing semifield is a
	field; see \cite{knuth1965finite,hughes1973projective}. To classify
	semifield planes up to isomorphism, one must classify semifields up
	to \emph{isotopy}. In \cite{albert1942non}, Albert introduced this weaker equivalence
	relation and later proved that two
	semifields coordinatize isomorphic planes if and only if they are
	isotopic; see \cite{albert1960finite} and
	\cite{knuth1963finite}.
	
	One can also describe semifields by spread sets and linear sets in
	projective spaces which can be found in the survey \cite{lavrauw2011finite}, or by nonsingular
	tensors introduced by Lavrauw in \cite{lavrauw2013tensors}. The spread set description has
	a direct interpretation in coding theory. For a semifield of order
	$p^n$, a choice of basis over $\F_p$ gives a linear maximum rank
	distance code of $n\times n$ matrices over $\F_p$ with minimum rank
	distance $n$; see \cite{sheekeysurvey} for more related results.
	
	Semifields are strongly related to other geometric and algebraic objects. In odd characteristic, commutative presemifields correspond to planar polynomials of a special shape, called Dembowski-Ostrom polynomials; see  \cite{coulter2008commutative} and \cite{dembowski1968planes}.
	For commutative semifields of odd order and dimension two over their
	middle nucleus, the same pairs of additive maps that describe the
	multiplication also give rise to semifield flocks of quadratic cones
	and translation ovoids of parabolic quadrics $Q(4,q)$ which are studied in \cite{ball2004six,blokhuis2003classification}.
	In characteristic two, symplectic semifields
	can be used to construct $\mathbb Z_4$-linear Kerdock and Preparata
	codes; see \cite{calderbank1997z4} and \cite{kantor2004symplectic}.
	More recently, Micheli and
	Papikian~\cite{micheli2026semifields,micheli2026new} constructed
	spread sets by letting spaces of endomorphisms of Drinfeld modules
	act on torsion modules. Their approach recovers cyclic semifields \cite{petit1966certains,Jha1989analog,lavrauw2013semifields,santonastaso2026autotopism}  and yields new
	semifields. For further background we refer to the surveys of
	Kantor~\cite{Kantor2006finite}, Lavrauw and
	Polverino~\cite{lavrauw2011finite}, and Sheekey~\cite{sheekeysurvey}.
	
	\subsection{How many semifields are there?}
	
	For a prime power $N=p^n$, let $s(N)$ denote the number of isotopy
	classes of semifields of order $N$. By Albert's theorem, $s(N)$ also
	counts the isomorphism classes of semifield planes of order $N$.
	
	A finite field is determined up to isomorphism by its order.
	For semifields, little is known about the growth of $s(N)$.
	We have $s(p)=s(p^2)=1$~\cite{knuth1965finite}. In dimension three,
	Menichetti~\cite{menichetti1977kaplansky} proved a conjecture of
	Kaplansky by showing that every semifield of order $p^3$ is a field
	or is isotopic to one of Albert's generalized twisted
	fields~\cite{albert1961generalized}. Nagy and
	the thrid author~\cite{nagy2026semifields} showed that the analogous
	statement in dimension five fails over arbitrarily large finite fields. 
	In general, once we fix a basis over $\F_p$, the multiplication
	of a presemifield of order $p^n$ is determined by a $n\times n\times n$ cubical array over $\F_p$ which is called a Knuth's cube. This gives the elementary upper bound
	\[
	s(N)\leq p^{n^3}=N^{(\log_p N)^2}.
	\]
	
	In his
	survey~\cite[Section~6, p.~110]{Kantor2006finite}, Kantor formulated the following conjecture.
	
	\begin{kantorconjecture}
		The number $s(N)$ of isotopy classes of semifields of order $N$ is
		not bounded above by any polynomial in $N$.
	\end{kantorconjecture}
	
	For even orders the conjecture follows from a construction of Kantor
	and Williams~\cite{kantor2004symplectic}. Let $N=q^m$, where $q$ is
	even and $m$ is odd, and let $\rho(m)$ be the number of prime factors
	of $m$, counted with multiplicity. Starting from a Desarguesian plane
	of order $N$, Kantor and Williams constructed symplectic semifields
	by passing repeatedly from symplectic spreads to orthogonal spreads
	and back along a chain of subfields of $\F_{q^m}$. If $m$ is not a
	power of $3$ and $\rho(m)\geq 3$, their construction gives more than
	\[
	\frac{N^{\rho(m)-1}}{(\log_2 N)^2}
	\]
	isotopy classes. If $m$ is a power of $3$, $\rho(m)\geq 4$ and $q>2$,
	the same bound holds with exponent $\rho(m)-2$ in the
	numerator~\cite[Theorem~4.15(iii)]{kantor2004symplectic}.
	Thus the exponent grows with the length of a longest chain of
	subfields between $\F_q$ and $\F_{q^m}$.
	Kantor~\cite{kantor_commutative_2003} proved the conjecture for
	commutative semifields of even order. The correspondence between
	symplectic and orthogonal spreads used in these constructions is
	specific to characteristic two.
	
	For odd $N$, Kantor observed in 2006 that fewer than $N^3$ pairwise
	nonisomorphic semifield planes of order $N$ were
	known~\cite[p.~110]{Kantor2006finite}. Many new constructions have appeared
	since then. We refer, for instance, to
	\cite{ebert2009infinite,Johnson2009generalization,zhou2013twoparameter,%
		sheekey2020new,gologlu2023exponential,koelsch2024unifying,%
		lobillo2025quotients,gologlu2026commutative,koelsch2026iterative,%
		micheli2026new} and the references therein. Counting the isotopy
	classes in a given family is difficult, and only a few such counts
	are known.
	
	In the commutative case,  Pott and the third author~\cite{zhou2013twoparameter}
	obtained a lower bound quadratic in $n=\log_p N$ for suitable $n$.
	G\"olo\u{g}lu and the first author~\cite{gologlu2023exponential} subsequently
	constructed a family of commutative semifields of order $p^n$ for
	every $n$ divisible by $4$ that is not a power of $2$. Up to factors
	polynomial in $n$, their family represents $p^{n/4}$ isotopy classes.
	For fixed $p$ this number is exponential in $n$, settling Pott's
	question~\cite[p.~180]{pott2016almost} of whether a polynomial in $n$
	could bound the number of such classes. In terms of the order $N$,
	however, the count is $N^{1/4+o(1)}$.
	
	Without the commutativity assumption, the strongest previous lower
	bound we know of for odd orders comes from the count of Taniguchi
	semifields by G\"olo\u{g}lu and
	the first author~\cite{gologlu2024counting}. For $N=p^{2m}$ with $m\geq3$, the subfamily they count
	represents $p^{m+s}$ isotopy classes up to factors polynomial
	in $m$, where $s$ is the largest divisor of $m$ strictly
	smaller than $m/2$.
	Since $s\leq m/3$, we have $p^{m+s}\leq N^{2/3}$.
	In particular, none of these estimates gives $s(N)\geq cN$ for a
	fixed $c>0$ along an infinite sequence of odd orders.
	
	\subsection{Main results}
	
	We prove Kantor's conjecture in every odd characteristic.
	
	\begin{theorem}
		\label{th:main}
		Let $q$ be an odd prime power and $r\geq5$ an integer.
		If $N=q^{2^{r+1}}$, then
		\[
		s(N)>N^{\,r-4}.
		\]
	\end{theorem}
	
	Let $p$ be an odd prime and $n$ a positive integer. Write $n=2^a b$
	with $b$ odd, so that $a=\nu_2(n)$. If $a\geq 6$, taking $q=p^b$ and $r=a-1$ in
	\Cref{th:main} gives
	\[
	s(p^n)>p^{n(\nu_2(n)-5)}.
	\]
	When $n$ is a power of two, we can express the exponent directly in
	terms of $N$.
	
	\begin{corollary}
		\label{cor:kantor}
		Let $p$ be an odd prime. For every integer $r\geq 5$ and
		$N=p^{2^{r+1}}$, we have
		\[
		s(N)>N^{\,\log_2\log_p N-5}.
		\]
		In particular, for every polynomial $P(X)\in\mathbb R[X]$ there is
		a power $N$ of $p$ such that $s(N)>P(N)$. Consequently, no
		polynomial in $N$ bounds the number of pairwise nonisomorphic
		semifield planes of odd order $N$.
	\end{corollary}
As in the construction of Kantor and Williams, the exponent in
\Cref{th:main} grows with the length of a tower of finite fields.
There is an interesting symmetry between the two constructions
in the choice of the extensions in the tower. In characteristic
two, Kantor and Williams~\cite{kantor2004symplectic} use a tower
of extensions of odd degree, whereas in odd characteristic we
use a tower of quadratic extensions. Thus, in both constructions,
the degree of each successive extension is relatively prime to
the characteristic. In particular, for each extension $\LL/\K$ in
either tower, the relative trace induces a decomposition
\[
\LL=\K\oplus\ker(\Tr_{\LL/\K}).
\]

In our construction, we use the relative traces along the tower
to test the invertibility of the matrices in our spread sets.
More precisely, let 
	\[
	\F_q=\K_0\subset \K_1\subset\cdots\subset \K_r=\E,
	\qquad
	\K_i=\F_{q^{2^i}},
	\]
	be the tower from $\F_q$ to $\E$. We construct spread sets of
	$2\times2$ matrices over $\E$ of the form
	\[
	M(x)=\begin{pmatrix} x_1 & x_2\\ -f(x)_2 & f(x)_1\end{pmatrix},
	\qquad x=(x_1,x_2)^{\trp}\in\E^2,
	\]
	where the $\F_q$-linear map $f\colon\E^2\to\E^2$ is defined using
	a decomposition
	\[
	\E^2=\F_q u\oplus\F_q v\oplus \K_1z_1\oplus\cdots\oplus\K_rz_r
	\]
	and the corresponding trace coordinates
	\[
	\Tr_{\E/\F_q}(x\cdot u),\ \Tr_{\E/\F_q}(x\cdot v)\in\F_q,
	\qquad
	\Tr_{\E/\K_i}(x\cdot z_i)\in\K_i\quad(1\leq i\leq r).
	\]
	These coordinates determine $x$. We choose $f$ so that the trace
	of $\det M(x)=x\cdot f(x)$ to $\F_q$ is an anisotropic binary
	quadratic form in the first two coordinates. If $\det M(x)=0$, taking traces up the tower forces the
	coordinates to vanish successively, and hence $x=0$.
	Since $f$ is $\F_q$-linear and the first row of $M(x)$ determines
	$x$, the matrices $M(x)$ form an $\F_q$-subspace of $M_2(\E)$
	of order $N$ in which every nonzero matrix is invertible.
	Thus they form a spread set.
	
	To count the spread sets, we start with a fixed decomposition.
	We vary each $z_i$ by adding a vector in $\bigoplus_{j>i}\K_jz_j$,
	and vary $u$ and $v$ independently by adding vectors in
	$\bigoplus_{j=1}^r\K_jz_j$. This gives $N^r$ choices. The first
	row of $M(x)$ identifies $x$, so the spread set determines $f$.
	From $f$ we can recover $u$ and $v$, then $z_1,\ldots,z_r$ in
	turn. Thus all $N^r$ spread sets are distinct. Since the matrices
	act $\E$-linearly on $\E^2$, fewer than $N^4$ of these spread sets
	can belong to a single isotopy class.
	
	We also determine the nuclei of the semifields in our family.
	For $r\geq 2$, the left and middle nuclei and the center all have
	order $q$, while the right nucleus has order $q^{2^r}$.
	In particular, these semifields are two-dimensional over their
	right nucleus and none of them is isotopic to a commutative
	semifield.

	In \Cref{sec:preliminaries} we recall some basic notions
	concerning semifields and spread sets. In \Cref{sec:construction} we construct
	the spread sets and determine their nuclei. We count the isotopy
	classes in \Cref{sec:counting}, proving \Cref{th:main} and
	\Cref{cor:kantor}. We conclude with a few remarks in \Cref{sec:conclusions}.
	
	\section{Preliminaries}
	\label{sec:preliminaries}

	Let $p$ be a prime and let $V$ be a nonzero finite-dimensional
	$\F_p$-vector space. Given an $\F_p$-bilinear multiplication
	$\star$ on $V$, we call $\SSS=(V,+,\star)$ a
	\textbf{presemifield} if, for every nonzero $a\in V$, the left
	and right multiplication maps
	\[
	L_a\colon b\longmapsto a\star b,\qquad
	R_a\colon b\longmapsto b\star a
	\]
	are bijective. If the multiplication has an identity, we call
	$\SSS$ a \textbf{semifield}. In either case, the
	\textbf{order} of $\SSS$ is $|V|$.
	
	Let $\SSS=(V,+,\star)$ and $\SSS'=(V',+,\star')$ be two
	presemifields. Following Albert~\cite{albert1942non}, we call
	a triple $(F,G,H)$ of additive bijections from $V$ to $V'$
	an \textbf{isotopism} from $\SSS$ to $\SSS'$ if
	\[
	H(x\star y)=F(x)\star' G(y)\qquad(x,y\in V).
	\]
	Two presemifields are \textbf{isotopic} if there is an isotopism
	between them. Isotopy is an equivalence relation and preserves
	the order. By \emph{Kaplansky's trick} (see
	\cite[p.~957]{kaplansky1953infinite} and
	\cite[Theorem~4.5.4]{knuth1965finite}),
	every finite presemifield is isotopic to a semifield.
	Thus $s(N)$ also counts the isotopy classes of
	presemifields of order $N$. 
	
	Let $\SSS=(V,+,\star)$ be a semifield. An element belongs to
	the \textbf{left}, \textbf{middle} or \textbf{right nucleus}, denoted by
	$\NN_l(\SSS)$, $\NN_m(\SSS)$ or $\NN_r(\SSS)$, respectively, if
	\[
	a\star(b\star c)=(a\star b)\star c
	\]
	holds whenever that element occupies the first, second or third
	position, respectively, and the other two elements range over $V$.
	The intersection of the three nuclei is the \textbf{nucleus}
	$\NN(\SSS)$. The \textbf{center} $Z(\SSS)$ consists of the elements
	of $\NN(\SSS)$ that commute with every element of $V$. The nuclei
	and the center are finite fields. In particular,
	$V$ is a right vector space over $\NN_r(\SSS)$, with scalar
	multiplication given by the semifield product. The orders of the left, middle and right nuclei and of the center
	are invariant under isotopy. 
	
	We denote by $\End_{\F_p}(V)$ the ring of additive maps of $V$ into itself.
	
	A \textbf{spread set} on $V$ is an additive subgroup $\C$ of $\End_{\F_p}(V)$ such that $|\C|=|V|$ and every nonzero element of $\C$ is invertible. A \textbf{labelling} of a spread set $\C$ on $V$ is an additive bijection $M\colon V\to\C$.
	
	We briefly recall the standard correspondence between presemifields
	and spread sets (see e.g.~\cite{knuth1965finite,lavrauw2011finite}).
	Given a presemifield $(V,+,\star)$, the set
	\[
	\C(V,\star):=\{L_x:x\in V\}
	\]
	is a spread set on $V$, with labelling $x\mapsto L_x$.
	Conversely, given a spread set $\C$ on $V$ and a labelling
	$M\colon V\to\C$, the multiplication
	\[
	x\star_M y:=M(x)(y),\qquad x,y\in V,
	\]
	defines a presemifield $(V,+,\star_M)$ with spread set $\C$.
	
	Moreover, two presemifields $(V,+,\star)$ and $(V',+,\star')$
	are isotopic if and only if there exist additive bijections
	$G,H\colon V\to V'$ such that
	\begin{equation}\label{eq:spreadisotopy}
		\C(V',\star')=H\,\C(V,\star)\,G^{-1}.
	\end{equation}
	Indeed, given $G,H$ satisfying Eq.~\eqref{eq:spreadisotopy}, the two
	labelings determine a unique additive bijection $F$ with
	$L'_{F(x)}=H L_x G^{-1}$. We call two spread sets related by
	Eq.~\eqref{eq:spreadisotopy} \textbf{isotopic}. In particular, different
	labelings of the same spread set give isotopic presemifields. For
	the corresponding criterion in terms of right multiplication maps,
	see~\cite[Proposition~2.1]{marino2012isotopisms}.
	
	We can also read off the nuclei from the spread set. For a spread
	set $\C$ on $V$, its left and right idealisers are
	\[
	\lid(\C)=\{A:A\C\subseteq\C\},\qquad
	\rid(\C)=\{A:\C A\subseteq\C\},
	\]
	where $A$ ranges over $\End_{\F_p}(V)$. We write $\cen(\C)$ for the
	centraliser of $\C$ in the same ring. Albert~\cite[Lemma~1 and Section~4]{albert1959collineation}
	describes the middle and right nuclei using right
	multiplication maps. The centralizer identity follows from
	Bruck~\cite[Lemma~17A]{bruck1944linear} applied to the
	opposite algebra.
	
	\begin{lemma}[see \textnormal{\cite[Proposition~5]{sheekey2020new}}]
		\label{lem:nucleiidealisers}
		Let $\SSS=(V,+,\star)$ be a semifield with spread set
		$\C=\C(V,\star)$. Then 
		\[
		\begin{aligned}
			\lid(\C)&=\{L_a:a\in\NN_l(\SSS)\},\\
			\rid(\C)&=\{L_b:b\in\NN_m(\SSS)\},\\
			\cen(\C)&=\{R_c:c\in\NN_r(\SSS)\}.
		\end{aligned}
		\]
		Their intersection is $\{L_a:a\in Z(\SSS)\}$.
	\end{lemma}
	
	\section{A family of semifields and their nuclei}
	\label{sec:construction}
	
	In this section, we construct a family of spread sets using relative traces
	along a tower of quadratic extensions. We then determine
	the nuclei and the center of the corresponding semifields. For a finite extension $\LL/\K$,
	we write $\Tr_{\LL/\K}$ and $\N_{\LL/\K}$ for the trace and norm
	from $\LL$ to $\K$, respectively.
	
	Let $q=p^e$ be an odd prime power and $r\geq 1$ an integer.
	Put $m=2^r$, $Q=q^m$ and $N=Q^2$. Consider the tower
	\[
	\F_q=\K_0\subset\K_1\subset\cdots\subset\K_r=\E,
	\qquad \K_i=\F_{q^{2^i}}.
	\]
	Write $k_i=|\K_i|$ and $T_i=\Tr_{\E/\K_i}$. For $1\leq i\leq r$, let
	$\sigma_i\colon t\mapsto t^{k_{i-1}}$ be the nontrivial automorphism of
	$\K_i$ over $\K_{i-1}$ and write $\N_i(t)=\N_{\K_i/\K_{i-1}}(t)=t\sigma_i(t)$.
	
	Fix a nonsquare $d\in\F_q^\times$. For each $1\leq i\leq r$,
	choose a nonzero $\lambda_i\in\K_i$ of trace zero over $\K_{i-1}$,
	so that $\sigma_i(\lambda_i)=-\lambda_i$. We let 
	\[V=\E^2
	\]
	and we regard the elements of $V$ as column vectors and write
	$x\cdot y=x^{\trp}y$.
	\begin{definition}
		A tuple $\ft=(u,v,z_1,\ldots,z_r)\in V^{r+2}$ is \textbf{admissible} if
		\begin{equation}\label{eq:split}
			V=\F_q u\oplus\F_q v\oplus\K_1z_1\oplus\cdots\oplus\K_rz_r.
		\end{equation}
		We denote by $\cT$  the set of admissible tuples. \end{definition} Since $q$ is odd,
	$\lambda_i\notin\K_{i-1}$ and hence
	$\K_i=\K_{i-1}\oplus\lambda_i\K_{i-1}$. Thus the choice
	\[
	u=e_1,\quad v=\lambda_1e_1,\quad
	z_i=\lambda_{i+1}e_1\ (1\leq i<r),\quad z_r=e_2,
	\]
	where $e_1,e_2$ are the standard basis vectors of $\E^2$, gives an
	admissible tuple. We call it the \textbf{standard tuple}.

	\begin{lemma}\label{lem:tracepairing}
		Fix $\ft=(u,v,z_1,\ldots,z_r)\in\cT$. The map
		\begin{equation}\label{eq:coordinates}
			\begin{aligned}
				\chi\colon V&\longrightarrow \F_q\times\F_q\times\K_1\times\cdots\times\K_r,\\
				x&\longmapsto\bigl(T_0(x\cdot u),T_0(x\cdot v),
				T_1(x\cdot z_1),\ldots,T_r(x\cdot z_r)\bigr)
			\end{aligned}
		\end{equation}
		is an isomorphism of $\F_q$-vector spaces.
	\end{lemma}
	
	\begin{proof}
		The map $\chi$ is $\F_q$-linear. For $y\in V$, write
		\[
		y=\alpha u+\beta v+\sum_{i=1}^r c_i z_i,
		\qquad \alpha,\beta\in\F_q,\quad c_i\in\K_i.
		\]
		For each $i$, the transitivity of the trace and the $\K_i$-linearity of
		$T_i$ give
		\[
		T_0(x\cdot c_i z_i)
		=\Tr_{\K_i/\F_q}\bigl(T_i(c_i(x\cdot z_i))\bigr)
		=\Tr_{\K_i/\F_q}\bigl(c_i T_i(x\cdot z_i)\bigr).
		\]
		Hence
		\begin{equation}\label{eq:tracepairing}
			T_0(x\cdot y)=\alpha T_0(x\cdot u)+\beta T_0(x\cdot v)
			+\sum_{i=1}^r\Tr_{\K_i/\F_q}\bigl(c_i T_i(x\cdot z_i)\bigr).
		\end{equation}
		If $\chi(x)=0$, then $T_0(x\cdot y)=0$ for every $y\in V$.
		The trace pairing is nondegenerate, so $x=0$. Hence $\chi$ is
		injective. Both spaces have dimension $2+\sum_{i=1}^r2^i=2m$
		over $\F_q$, so $\chi$ is an isomorphism.
	\end{proof}
	
	We call the entries of $\chi(x)$ in Eq.~\eqref{eq:coordinates} the
	\textbf{trace coordinates of $x$ with respect to $\ft$}.
	For $1\leq i\leq r+1$, put
	\[
	V_i=\{x\in V:T_0(x\cdot u)=T_0(x\cdot v)=0,\quad
	T_j(x\cdot z_j)=0\text{ for }1\leq j<i\}.
	\]
	By \Cref{lem:tracepairing}, $\dim_{\F_q} V_i=2m-2^i$ and
	$V_{r+1}=\{0\}$. For $1\leq i\leq r$, the map
	$x\mapsto T_i(x\cdot z_i)$ sends $V_i$ onto $\K_i$ with kernel
	$V_{i+1}$.
	
	A $2\times2$ matrix with rows $(x_1,x_2)$ and $(-y_2,y_1)$
	has determinant $x\cdot y$. To construct a spread set, it therefore
	suffices to find an $\F_q$-linear map $x\mapsto y$ for which
	$x\cdot y\ne0$ whenever $x\ne0$. We use the trace coordinates
	of $x$ to specify the coefficients of $y$ in Eq.~\eqref{eq:split}.
	Set
	\begin{equation}\label{eq:deff}
		f_{\ft}(x)=T_0(x\cdot u)u-d\,T_0(x\cdot v)v+
		\sum_{i=1}^r\lambda_i\sigma_i\bigl(T_i(x\cdot z_i)\bigr)z_i.
	\end{equation}
	Each map $t\mapsto\lambda_i\sigma_i(t)$ is an $\F_q$-linear bijection of
	$\K_i$. It follows from \Cref{lem:tracepairing} and Eq.~\eqref{eq:split}
	that $f_{\ft}$ is an $\F_q$-linear bijection of $V$. Set
	\begin{equation*}
		M_{\ft}(x):=\begin{pmatrix}
			x_1 & x_2\\ -f_{\ft}(x)_2 & f_{\ft}(x)_1
		\end{pmatrix},
		\qquad
		\C_{\ft}:=\{M_{\ft}(x):x\in V\}.
	\end{equation*}
	Write $D_{\ft}(x)=\det M_{\ft}(x)=x\cdot f_{\ft}(x)$.
	
	\begin{theorem}\label{th:spreadset}
		For every $\ft\in\cT$, the set $\C_{\ft}$ is an $\F_q$-linear
		spread set on $V$ with labeling $x\mapsto M_{\ft}(x)$. Moreover,
		\[
		T_0(D_{\ft}(x))=T_0(x\cdot u)^2-d\,T_0(x\cdot v)^2
		\qquad(x\in V)
		\]
		and, for $1\leq i\leq r$,
		\begin{equation}\label{eq:tracenorm}
			T_i(D_{\ft}(x))=\lambda_i\N_i\bigl(T_i(x\cdot z_i)\bigr)
			\qquad(x\in V_i).
		\end{equation}
		In particular,
		\begin{equation}\label{eq:fullflag}
			\{x\in V:T_i(D_{\ft}(x))=0\}=V_{i+1}
			\qquad(0\leq i\leq r).
		\end{equation}
	\end{theorem}
	
	\begin{proof}
		Fix $x\in V$. For $1\leq j\leq r$, let
		$c_j=\lambda_j\sigma_j(T_j(x\cdot z_j))$ be the coefficient
		of $z_j$ in Eq.~\eqref{eq:deff}. Since $c_j\in\K_j$, we have
		\[
		T_j(x\cdot c_jz_j)=c_j T_j(x\cdot z_j)
		=\lambda_j\N_j\bigl(T_j(x\cdot z_j)\bigr).
		\]
		Since the norm lies in $\K_{j-1}$, taking one more trace gives
		\[
		T_{j-1}(x\cdot c_jz_j)
		=\bigl(\lambda_j+\sigma_j(\lambda_j)\bigr)
		\N_j\bigl(T_j(x\cdot z_j)\bigr)=0.
		\]
		By transitivity, for every $0\leq i<j$ we have
		\[
		T_i(x\cdot c_jz_j)
		=\Tr_{\K_{j-1}/\K_i}\bigl(T_{j-1}(x\cdot c_jz_j)\bigr)=0.
		\]
		Applying Eq.~\eqref{eq:tracepairing} with $y=f_{\ft}(x)$, we obtain
		\[
		T_0(D_{\ft}(x))=T_0(x\cdot u)^2-d\,T_0(x\cdot v)^2.
		\]
		Since $d$ is a nonsquare in $\F_q$, this expression vanishes
		precisely when $T_0(x\cdot u)=T_0(x\cdot v)=0$, or equivalently,
		when $x\in V_1$.
		
		Let $1\leq i\leq r$. For $x\in V_i$, Eq.~\eqref{eq:deff} reduces to
		\[
		f_{\ft}(x)=\sum_{j=i}^r c_jz_j.
		\]
		For $j>i$ we have $T_i(x\cdot c_jz_j)=0$, so
		\[
		T_i(D_{\ft}(x))
		=\sum_{j=i}^r T_i(x\cdot c_jz_j)
		=\lambda_i\N_i\bigl(T_i(x\cdot z_i)\bigr),
		\]
		which proves Eq.~\eqref{eq:tracenorm}.
		
		The calculation of $T_0(D_{\ft}(x))$ proves Eq.~\eqref{eq:fullflag}
		for $i=0$. For $1\leq i\leq r$, assume that
		Eq.~\eqref{eq:fullflag} holds for $i-1$. Since
		$T_{i-1}=\Tr_{\K_i/\K_{i-1}}\circ T_i$,
		\[
		\{x\in V:T_i(D_{\ft}(x))=0\}
		\subseteq\{x\in V:T_{i-1}(D_{\ft}(x))=0\}=V_i.
		\]
		On $V_i$, Eq.~\eqref{eq:tracenorm} gives
		\[
		T_i(D_{\ft}(x))=0
		\ \Longleftrightarrow\ T_i(x\cdot z_i)=0
		\ \Longleftrightarrow\ x\in V_{i+1},
		\]
		since $\lambda_i\ne0$ and the norm vanishes only at zero.
		This proves Eq.~\eqref{eq:fullflag} by induction.
		
		Finally, $T_r=\id_{\E}$ and $V_{r+1}=\{0\}$. Taking $i=r$ in
		Eq.~\eqref{eq:fullflag}, we obtain
		\[
		M_{\ft}(x)\in\GL_2(\E)
		\ \Longleftrightarrow\ D_{\ft}(x)\ne0
		\ \Longleftrightarrow\ x\ne0.
		\]
		The first row of $M_{\ft}(x)$ determines $x$. Moreover, the
		$\F_q$-linearity of $f_{\ft}$ gives
		\[
		M_{\ft}(ax+by)=aM_{\ft}(x)+bM_{\ft}(y)
		\qquad(a,b\in\F_q,\ x,y\in V).
		\]
		Thus $\C_{\ft}$ is an $\F_q$-subspace of $M_2(\E)$ of order $|V|$
		in which every nonzero matrix is invertible, as required.
	\end{proof}
	
	By \Cref{th:spreadset}, the multiplication
	\[
	x\star_{\ft}y:=M_{\ft}(x)\,y,\qquad x,y\in V,
	\]
	defines a presemifield 
	\[\SSS_{\ft}=(V,+,\star_{\ft})\] of order $N=q^{2m}$
	with spread set $\C(V,\star_{\ft})=\C_{\ft}$. Moreover,
	$x\star_{\ft}(cy)=c\,(x\star_{\ft}y)$ for all $x,y\in V$ and $c\in\E$.

	To determine the nuclei, we use Eq.~\eqref{eq:tracenorm} first at the
	top of the tower, with $i=r$, and then at the bottom, with $i=1$.
	
	\begin{theorem}\label{th:nuclei}
		Suppose that $r\geq 2$ and let $\ft\in\cT$.
		If $\SSS$ is a semifield isotopic to $\SSS_{\ft}$, then
		\[
		|\NN_l(\SSS)|=|\NN_m(\SSS)|=|Z(\SSS)|=q
		\qquad\text{and}\qquad
		|\NN_r(\SSS)|=q^m.
		\]
		In particular, $\SSS$ is two-dimensional over its right nucleus
		and is not isotopic to a commutative semifield.
	\end{theorem}
	
	\begin{proof}
		For brevity, write $M=M_{\ft}$, $f=f_{\ft}$,
		$D=D_{\ft}$ and $I=\id_V$.
		By \Cref{lem:tracepairing}, there is a unique $x_0\in V$
		such that $\chi(x_0)=(0,\ldots,0,1)$. Since $T_r=\id_{\E}$,
		we have $x_0\in V_r$ and $x_0\cdot z_r=1$. Then
		\[
		f(x_0)=\lambda_r z_r,\qquad D(x_0)=\lambda_r.
		\]
		The spread set $\C=\C_{\ft}M(x_0)^{-1}$ contains $I$. We can label $\C$ so that it defines
		a semifield $\SSS$. This semifield is isotopic to $\SSS_{\ft}$
		by Eq.~\eqref{eq:spreadisotopy}. 
		
		By \Cref{lem:nucleiidealisers}, both idealizers of $\C$ are
		fields contained in $\C$. The $\F_q$-linearity of $\C$ and the
		$\E$-linearity of its elements imply that both idealizers contain
		$\F_q I$. Since $V$ is a vector space over each of them, their
		degrees over $\F_q$ divide $\dim_{\F_q}V=2^{r+1}$. Suppose that one of them properly contains $\F_q I$.
		Its degree over $\F_q$ is then even, so it contains a
		subfield of order $q^2$. Since $X^2-d$ splits over
		$\F_{q^2}$, this subfield contains a matrix $A$ such that
		$A^2=dI$. Since $A\in\C$, we can write $AM(x_0)=M(x)$ for some $x\in V$.
		The identity $A^2=dI$ gives $(\det A)^2=d^2$, so
		$\det A=\pm d\in\F_q^\times$. As $D(x_0)=\lambda_r$, we obtain
		\[
		T_{r-1}(D(x))=\det A\,T_{r-1}(D(x_0))=0.
		\]
		By Eq.~\eqref{eq:fullflag}, $x\in V_r$. Putting $t=x\cdot z_r$
		and $\alpha=\sigma_r(t)$, we get
		\[
		f(x)=\lambda_r\sigma_r(t)z_r=\alpha f(x_0).
		\]
		The second row of $AM(x_0)$ is therefore $\alpha$ times the
		second row of $M(x_0)$. Multiplying on the right by $M(x_0)^{-1}$
		shows that the second row of $A$ is $(0,\alpha)$. In particular,
		$A^2=dI$ gives $\alpha^2=d$. Both roots of $X^2-d$ lie in
		$\K_1$, and $r\geq2$ gives $\K_1\subseteq\K_{r-1}$. Thus
		$\sigma_r$ fixes $\alpha$, and Eq.~\eqref{eq:tracenorm} with $i=r$ gives
		\[
		\det A=\frac{D(x)}{D(x_0)}
		=\N_r(t)=\N_r(\alpha)=\alpha^2.
		\]
		It follows that both diagonal entries of $A$ are $\alpha$.
		The upper right entry of $A^2$ is then $2\alpha$ times the
		upper right entry of $A$. Since $2\alpha\ne0$, we get $A=\alpha I$.
		
		The scalar matrix $\alpha I$ commutes with every member of $\C$.
		Since it lies in one of the two idealizers, we have
		$\alpha\C\subseteq\C$. Multiplying on the right by $M(x_0)$ gives
		$\alpha\C_{\ft}\subseteq\C_{\ft}$. Comparing first rows and then
		taking determinants, we obtain
		\[
		M(\alpha y)=\alpha M(y),\qquad D(\alpha y)=dD(y)
		\qquad(y\in V).
		\]
		By \Cref{lem:tracepairing}, we can choose $y\in V_1$ with
		$T_1(y\cdot z_1)=1$. Then $T_0(D(\alpha y))=dT_0(D(y))=0$,
		so $\alpha y\in V_1$ by Eq.~\eqref{eq:fullflag}. Now
		$T_1(\alpha y\cdot z_1)=\alpha$ and $\sigma_1(\alpha)=-\alpha$,
		since $d$ is a nonsquare in $\F_q$. Applying
		Eq.~\eqref{eq:tracenorm} with $i=1$ gives
		\[
		d\lambda_1=dT_1(D(y))=T_1(D(\alpha y))
		=\lambda_1\N_1(\alpha)=-d\lambda_1,
		\]
		a contradiction.
		
		We have proved that
		\[
		\lid(\C)=\rid(\C)=\F_q I\subseteq\E I\subseteq\cen(\C).
		\]
		By \Cref{lem:nucleiidealisers}, the left and middle nuclei and
		the center of $\SSS$ have order $q$, while $|\NN_r(\SSS)|\geq Q$.
		If $|\NN_r(\SSS)|>Q$, the equality $|\SSS|=Q^2$ forces
		$\SSS$ to have dimension one over $\NN_r(\SSS)$. Then
		$\SSS=\NN_r(\SSS)$ would be a field, contrary to
		$|\NN_l(\SSS)|=q$. Hence $|\NN_r(\SSS)|=Q$ and $\SSS$ is
		two-dimensional over its right nucleus. In a commutative
		semifield the left and right nuclei coincide. Since their
		orders here are different, no semifield isotopic to $\SSS_{\ft}$
		is commutative.
	\end{proof}
	
	\begin{remark}\label{rem:rone}
		The hypothesis $r\geq 2$ in \Cref{th:nuclei} is necessary.
		Let $r=1$, so $\E=\K_1$, and take $\lambda_1=(\sqrt d)^{-1}$,
		where $\sqrt d$ is a square root of $d$ in $\K_1$. For the
		standard tuple, Eq.~\eqref{eq:deff} gives
		$f_{\ft}(x)=(2\sigma_1(x_1),\lambda_1\sigma_1(x_2))^{\trp}$.
		Hence
		\[
		M_{\ft}(x)=\begin{pmatrix}x_1&x_2\\-\lambda_1\sigma_1(x_2)&2\sigma_1(x_1)\end{pmatrix}.
		\]
		For $\alpha\in\K_1$ and $x\in V$ we have
		\[
		\begin{pmatrix}\alpha&0\\0&\sigma_1(\alpha)\end{pmatrix}
		M_{\ft}(x)=M_{\ft}(\alpha x),
		\]
		so $|\lid(\C_{\ft})|\geq q^2$. Left idealizers are conjugate
		under Eq.~\eqref{eq:spreadisotopy}. By \Cref{lem:nucleiidealisers},
		every semifield isotopic to $\SSS_{\ft}$ therefore has left
		nucleus of order at least $q^2$.
	\end{remark}
	
	\begin{remark}
		For every odd $m\geq3$, the opposites of the semifields
		constructed by Ebert, Marino, Polverino and
		Trombetti~\cite[Theorems~4.1--4.3]{ebert2009infinite}
		have order $q^{2m}$ and the same orders of the nuclei
		and center as in \Cref{th:nuclei}. The iterative
		construction in~\cite[Theorem~5.2]{koelsch2026iterative}
		also gives such examples for certain odd values of $m$.
		In our construction $m=2^r$.
	\end{remark}
	
	\section{Superpolynomially many isotopy classes}
	\label{sec:counting}
	
	The aim of this section is to prove \Cref{th:main}.
	We keep the notation of \Cref{sec:construction}.
	We first show that each isotopy class contains fewer than $N^4$
	spread sets in $M_2(\E)$. We then exhibit $N^r$ admissible tuples
	giving rise to pairwise distinct spread sets.
	
	In Eq.~\eqref{eq:spreadisotopy} we assumed only that $G$ and $H$ were
	additive bijections. When both spread sets consist of $\E$-linear
	maps, $G$ and $H$ are $\E$-semilinear with the same companion
	automorphism. We recall the following characterization of isotopy in terms
	of spread sets. For $\rho\in\Aut(\E)$, we write $y^\rho$ and $M^\rho$ for the
	vector and matrix obtained by applying $\rho$ to each entry.
	
	\begin{proposition}[see \textnormal{\cite[Theorem~7]{lavrauw2011finite} and
			\cite[Proposition~3]{sheekey2020new}}]
		\label{lem:semilinear}
		Two spread sets $\C,\C'\subseteq M_2(\E)$ on $V$ are
		isotopic if and only if there exist $A,B\in\GL_2(\E)$
		and $\rho\in\Aut(\E)$ such that
		\[
		\C'=A\C^\rho B,
		\]
		where $\C^\rho=\{M^\rho:M\in\C\}$.
	\end{proposition}
	
	We now use \Cref{lem:semilinear} to bound the number of spread
	sets in $M_2(\E)$ belonging to a single isotopy class.
	
	\begin{corollary}\label{cor:classsize}
		Let $\C\subseteq M_2(\E)$ be a spread set on $V$. The number of
		spread sets on $V$ contained in $M_2(\E)$ and isotopic to $\C$
		is at most
		\[
		\frac{em\,\lvert\GL_2(\E)\rvert^2}{Q-1}<N^4.
		\]
	\end{corollary}
	
	\begin{proof}
		By \Cref{lem:semilinear}, every such spread set has the form
		$A\C^\rho B$. For every $\zeta\in\E^\times$ we have
		\[
		(\zeta A)\C^\rho(\zeta^{-1}B)=A\C^\rho B.
		\]
		Hence at least $Q-1$ distinct triples $(\rho,A,B)$ give the
		same image. Since $\lvert\Aut(\E)\rvert=em$, this proves the first bound.
		Finally, $Q=p^{em}\geq3^{em}\geq1+2em$ and
		$\lvert\GL_2(\E)\rvert=(Q^2-1)(Q^2-Q)<Q^4$, so
		\[
		\frac{em\,\lvert\GL_2(\E)\rvert^2}{Q-1}<Q^8=N^4.\qedhere
		\]
	\end{proof}
	
	By \Cref{cor:classsize}, it remains to find $N^r$ distinct spread
	sets among the $\C_{\ft}$. The tuple $\ft$ is not in general
	determined by $\C_{\ft}$. For instance, replacing $u$ by $-u$
	leaves Eq.~\eqref{eq:deff} unchanged. To avoid repetitions, we treat
	$\F_q u\oplus\F_q v$ as a single summand in Eq.~\eqref{eq:split} and
	fix each vector modulo the sum of the subsequent summands.
	
	Fix a reference tuple
	$\ft^\circ=(u^\circ,v^\circ,z_1^\circ,\ldots,z_r^\circ)\in\cT$,
	for instance the standard tuple. For
	$0\leq i\leq r$, put
	\[
	Z_i^\circ=\bigoplus_{j=i+1}^r\K_jz_j^\circ.
	\]
	Then $Z_r^\circ=\{0\}$ and $Z_i^\circ$ is a $\K_i$-subspace of
	$V$ of dimension $2m-2^{i+1}$ over $\F_q$. Let $\cTt$ consist of
	the tuples $\ft=(u,v,z_1,\ldots,z_r)$ satisfying
	\begin{equation}\label{eq:triangularfamily}
		u-u^\circ,\ v-v^\circ\in Z_0^\circ,\qquad
		z_i-z_i^\circ\in Z_i^\circ\quad(1\leq i\leq r).
	\end{equation}
	
	\begin{lemma}\label{lem:triangular}
		Every tuple in $\cTt$ is admissible, and $|\cTt|=N^r$.
	\end{lemma}
	
	\begin{proof}
		Let $\ft\in\cTt$ and suppose that
		\[
		\alpha u+\beta v+\sum_{i=1}^r c_i z_i=0,
		\qquad \alpha,\beta\in\F_q,\quad c_i\in\K_i.
		\]
		Since $Z_i^\circ$ is a $\K_i$-subspace of $V$,
		Eq.~\eqref{eq:triangularfamily} gives
		\[
		\K_i z_i\subseteq \K_i z_i^\circ\oplus Z_i^\circ
		=Z_{i-1}^\circ
		\qquad (1\leq i\leq r).
		\]
		In particular, each $c_i z_i$ belongs to $Z_0^\circ$. Hence
		\[
		\alpha u^\circ+\beta v^\circ
		=-\alpha(u-u^\circ)-\beta(v-v^\circ)
		-\sum_{i=1}^r c_i z_i\in Z_0^\circ.
		\]
		The admissibility of $\ft^\circ$ implies that $\alpha=\beta=0$.
		
		Suppose now that some $c_i$ is nonzero and let $i$ be the
		least such index. Since $\K_j z_j\subseteq Z_i^\circ$ for
		every $j>i$, we have
		\[
		c_i z_i^\circ
		=-c_i(z_i-z_i^\circ)-\sum_{j=i+1}^r c_j z_j
		\in Z_i^\circ,
		\]
		again contradicting the admissibility of $\ft^\circ$.
		Thus all coefficients vanish. The sum in Eq.~\eqref{eq:split}
		is therefore direct and, since its dimension over $\F_q$ is
		$2+\sum_{i=1}^r 2^i=2m$, it equals $V$.
		
		The choices in Eq.~\eqref{eq:triangularfamily} are independent.
		Hence
		\[
		|\cTt|=|Z_0^\circ|^2\prod_{i=1}^r|Z_i^\circ|
		=q^{\,2(2m-2)+\sum_{i=1}^r(2m-2^{i+1})}
		=q^{2mr}=N^r,
		\]
		where we used $\sum_{i=1}^r 2^{i+1}=4m-4$.
	\end{proof}

	\begin{lemma}\label{lem:recover}
		The $N^r$ spread sets $\C_{\ft}$ with $\ft\in\cTt$ are pairwise
		distinct.
	\end{lemma}
	
	\begin{proof}
		For each $x\in V$, the first row $x^{\trp}$ identifies
		$M_{\ft}(x)$ in $\C_{\ft}$. Its second row gives $f_{\ft}(x)$. For $0\leq i\leq r$, the map $x\mapsto T_i(x\cdot w)$
		determines $w\in V$. Indeed, composing this map with
		$\Tr_{\K_i/\F_q}$ gives $x\mapsto T_0(x\cdot w)$, and the
		trace pairing is nondegenerate.
		
		By Eq.~\eqref{eq:triangularfamily},
		\[
		f_{\ft}(x)\equiv T_0(x\cdot u)u^\circ
		-d\,T_0(x\cdot v)v^\circ \pmod{Z_0^\circ}.
		\]
		The images of $u^\circ$ and $v^\circ$ form an $\F_q$-basis
		of $V/Z_0^\circ$. Thus we recover $T_0(x\cdot u)$ and
		$T_0(x\cdot v)$ for every $x\in V$, and hence $u$ and $v$.
		
		Suppose that we have recovered $u,v,z_1,\ldots,z_{i-1}$.
		We can then subtract their contributions from $f_{\ft}(x)$
		in Eq.~\eqref{eq:deff}. Since $\K_j z_j\subseteq Z_i^\circ$ for
		$j>i$ and $z_i-z_i^\circ\in Z_i^\circ$, the remaining sum
		satisfies
		\[
		\sum_{j=i}^r \lambda_j\sigma_j\bigl(T_j(x\cdot z_j)\bigr)z_j
		\equiv \lambda_i\sigma_i\bigl(T_i(x\cdot z_i)\bigr)z_i^\circ
		\pmod{Z_i^\circ}.
		\]
		Since $\K_i z_i^\circ\cap Z_i^\circ=\{0\}$ and
		$t\mapsto\lambda_i\sigma_i(t)$ is a bijection of $\K_i$,
		we recover $T_i(x\cdot z_i)$ for every $x\in V$, and hence
		$z_i$. This determines the entire tuple by induction.
	\end{proof}

	The exponent $r$ in \Cref{lem:recover} is the length of the tower
	of quadratic extensions. The exponent $4$ in \Cref{cor:classsize}
	is independent of that length.
	
	We are now ready to prove our main result, which we recall for
	convenience.
	
	\newtheorem*{mainrestated}{\Cref{th:main}}
	\begin{mainrestated}
		Let $q$ be an odd prime power and $r\geq5$ an integer.
		If $N=q^{2^{r+1}}$, then
		\[
		s(N)>N^{\,r-4}.
		\]
	\end{mainrestated}
	
	\begin{proof}
		By \Cref{lem:triangular,lem:recover}, the set
		\[
		\cX=\{\C_{\ft}:\ft\in\cTt\}
		\]
		consists of $N^r$ distinct spread sets in $M_2(\E)$.
		By \Cref{cor:classsize}, each isotopy class contains fewer than
		$N^4$ members of $\cX$. Hence $\cX$ represents more than
		$N^r/N^4=N^{r-4}$ isotopy classes. By \Cref{th:spreadset}, each
		member of $\cX$ is the spread set of a presemifield of order $N$. Hence $s(N)>N^{r-4}$.
	\end{proof}
	
	\begin{remark}\label{rem:smallr}
		The argument works for every $r\geq1$. We state \Cref{th:main}
		for $r\geq5$ since the exponent $r-4$ is positive only in this range.
	\end{remark}
	
	In \Cref{th:main}, we may keep $q$ fixed and let $r$ tend to
	infinity. Since the exponent $r-4$ grows without bound, taking
	$q=p$ yields Kantor's conjecture in every odd characteristic.
	We recall the statement of \Cref{cor:kantor}.
	\newtheorem*{correstated}{\Cref{cor:kantor}}
	\begin{correstated}
		Let $p$ be an odd prime. For every integer $r\geq 5$ and
		$N=p^{2^{r+1}}$, we have
		\[
		s(N)>N^{\,\log_2\log_p N-5}.
		\]
		In particular, for every polynomial $P(X)\in\mathbb R[X]$ there is
		a power $N$ of $p$ such that $s(N)>P(N)$. Consequently, no
		polynomial in $N$ bounds the number of pairwise nonisomorphic
		semifield planes of odd order $N$.
	\end{correstated}
	
	\begin{proof}
		For $N=p^{2^{r+1}}$ we have $r=\log_2\log_p N-1$. Taking $q=p$ in
		\Cref{th:main} yields
		\[
		s(N)>N^{r-4}=N^{\log_2\log_p N-5}.
		\]
		Let $P(X)=\sum_{i=0}^k a_iX^i\in\mathbb R[X]$ and put
		$c_P=\sum_{i=0}^k|a_i|$. Choose $r\geq k+5$ so large that
		$N=p^{2^{r+1}}>c_P$. Then
		\[
		s(N)>N^{r-4}\geq N^{k+1}>c_P N^k\geq P(N).
		\]
		The last assertion follows since $s(N)$ also counts the
		isomorphism classes of semifield planes of order $N$.
	\end{proof}
	
    \begin{remark}
        It is not particularly difficult to get a slightly better lower bound on the number of non-isotopic presemifields contained in our construction. We chose to present the results like this to prevent technicalities that are not necessary for the resolution of Kantor's conjecture.
    \end{remark}

	\section{Concluding remarks}
	\label{sec:conclusions}
	
	By \Cref{th:nuclei}, none of the presemifields $\SSS_{\ft}$ with
	$r\geq2$ is isotopic to a commutative semifield.
	For commutative semifields of even order,
	Kantor~\cite[Theorem~1.1]{kantor_commutative_2003} proved that no
	polynomial in the order bounds the number of isotopy classes.
	For a fixed odd prime $p$, the lower bound of G\"olo\u{g}lu and
	the first author~\cite[Corollary~6.4]{gologlu2023exponential} for commutative
	semifields of order $p^n$ is exponential in $n$ when $4\mid n$ and
	$n$ is not a power of two. It remains open whether the number of isotopy
	classes grows superpolynomially in $p^n$. 
	
	\begin{problem}
		Is the number of isotopy classes of commutative semifields of
		odd order $N$ bounded above by a polynomial in $N$?
	\end{problem}
    As mentioned in the introduction, all semifields of order $p^n$ yield an additive maximum rank distance code of $n\times n$ matrices over $\F_p$ directly through their spread sets. Since nonisotopic semifields yield inequivalent codes (see e.g.~\cite{sheekeysurvey}),
    the resolution of Kantor's conjecture in \Cref{cor:kantor} immediately yields the following result in coding theoretic language:
    \begin{theorem} 
        For every prime $p$, the number of equivalence classes of additive
        maximum rank distance codes of $n\times n$ matrices over $\F_p$
        is not bounded above by any polynomial in $p^n$.
    \end{theorem}
    
	\section*{Declaration of AI use}
	The idea of approaching Kantor's conjecture through semifields of
	dimension two over a nucleus originated with the authors. To obtain
	superpolynomially many isotopy classes, we proposed introducing
	independent parameters at each step of a tower of field extensions.
	We asked OpenAI's ChatGPT to find coordinates in which we
	could vary these parameters while keeping the trace and norm conditions
	compatible throughout the tower. ChatGPT found the explicit formulas
	for the construction in \Cref{sec:construction}, in particular
	Eq.~\eqref{eq:deff}.
	
	The counting argument in \Cref{sec:counting} is due to the authors. Apart from that, ChatGPT was used only to assist with writing and checking the manuscript and with formal verification in Lean.
	
	\section*{Acknowledgments}
	Paolo Santonastaso is partially supported by the Italian National
	Group for Algebraic and Geometric Structures and their Applications
	(GNSAGA--INdAM). Yue Zhou is partially supported by the National
	Natural Science Foundation of China (No.~12371337).
	
	\bibliographystyle{abbrv}
	\bibliography{biblio}
	
\end{document}